\documentclass[11pt]{amsart}
\usepackage{amsmath,amssymb,amsthm}
\usepackage[T1]{fontenc}
\usepackage{lmodern}
\usepackage{microtype}
\usepackage{xcolor}
\usepackage[colorlinks=true,linkcolor=blue!50!black,citecolor=blue!50!black,urlcolor=blue!50!black]{hyperref}
\newtheorem{theorem}{Theorem}[section]
\newtheorem{corollary}[theorem]{Corollary}
\newtheorem{lemma}[theorem]{Lemma}
\newtheorem{proposition}[theorem]{Proposition}
\theoremstyle{remark}
\newtheorem{remark}[theorem]{Remark}
\numberwithin{equation}{section}
\newcommand{\C}{\mathcal C}
\newcommand{\A}{\mathcal A}
\newcommand{\B}{\mathcal B}
\newcommand{\D}{\mathcal D}
\newcommand{\E}{\mathcal E}

\newcommand{\Z}{\mathcal Z}
\newcommand{\one}{\mathbf 1}
\renewcommand{\Vec}{\mathrm{Vec}}
\newcommand{\FPdim}{\operatorname{FPdim}}
\newcommand{\Irr}{\operatorname{Irr}}
\newcommand{\FusSub}{\operatorname{FusSub}}
\newcommand{\id}{\operatorname{id}}
\hypersetup{pdftitle={Simple Drinfeld Centers from ADE Composites of Fibonacci Categories},pdfauthor={Huixuan He and Zhengwei Liu},pdfkeywords={Drinfeld centers, modular tensor categories, Fibonacci--Coxeter fusion categories, ADE}}
\title[Simple Drinfeld Centers from ADE Composites]{Simple Drinfeld Centers from ADE Composites of Fibonacci Categories}
\author{HUIXUAN HE}
\address{H. He, Department of Mathematics,
Tsinghua University, Beijing, China}
\email{hhx22@mails.tsinghua.edu.cn}
\author{ZHENGWEI LIU}
\address{Z. Liu, Yau Mathematical Sciences Center
and Department of Mathematics, Tsinghua University,
and Beijing Institute of Mathematical Sciences and Applications,
Beijing, China}
\email{liuzhengwei@mail.tsinghua.edu.cn}
\begin{document}
\begin{abstract}
Let $\Gamma$ be a finite ADE Dynkin diagram with at least two vertices, and let $\C(\Gamma)$ be any complex fusion category realizing the corresponding Fibonacci--Coxeter fusion rules. We prove that $\Gamma$ is connected if and only if the Drinfeld center of $\C(\Gamma)$ is simple, that is, has no nontrivial proper fusion subcategories. The positive realizations yield infinitely many pairwise inequivalent simple unitary modular tensor categories. These centers are Witt trivial but not weakly integral, and no fusion category in the Morita class of a connected realization admits a braiding. The proof uses parabolic subcategories, a half-braiding support obstruction across a Dynkin edge, and the M\"uger centralizer dimension formula, without computing modular data or assuming unitarity.
\end{abstract}
\maketitle

\section{Introduction}\label{sec:intro}
Modular tensor categories (MTCs) provide a common algebraic framework for quantum topology, representation theory, operator algebras and mathematical physics. They give rise to three-dimensional topological quantum field theories and encode the fusion and braiding of anyons. A fundamental problem is to understand not only how individual modular tensor categories can be constructed, but also what general principles govern their construction and their internal structure; see \cite{Rowell,RSW}.

Two classical sources of MTCs are quantum groups at roots of unity and twisted quantum doubles of finite groups. Subfactor theory offers a complementary source, through the Drinfeld centers of fusion categories arising as even parts. The quantum double of the Haagerup subfactor is a particularly striking example. The work of Evans--Gannon on Haagerup--Izumi modular data \cite{EG}, and subsequent center computations such as \cite{GI}, illustrate both the interest in exotic modular tensor categories and the subtlety of distinguishing them from more classical constructions. This motivates the search for systematic families of modular categories arising from new algebraic or geometric mechanisms.

In earlier work \cite{HL}, finite fusion categories were constructed by composing copies of the Fibonacci category according to ADE Dynkin diagrams. Each vertex $s$ corresponds to a Fibonacci generator $X_s$, with $X_s^{\otimes 2}\cong\one\oplus X_s$. The simple objects of the resulting Fibonacci--Coxeter category $\C(\Gamma)$ are indexed by the elements of the Coxeter group $W_\Gamma$, and tensor multiplication by the generators is governed by Coxeter length. Although Dynkin diagrams are familiar in Lie theory, quantum group theory and subfactor theory, their role here is different: they organize the mixed fusion relations between elementary tensor categories, rather than prescribe a Lie algebra or serve as a principal graph.

The present paper shows that this local fusion geometry controls a strong global property of the Drinfeld center. Recall that a nontrivial fusion category is \emph{simple} if its only fusion subcategories are $\Vec$ and itself. For a nondegenerate braided fusion category this is stronger than being \emph{prime}, which excludes only nontrivial proper nondegenerate fusion subcategories, or equivalently nontrivial braided Deligne product decompositions \cite{Muger}.

\begin{theorem}[Connectivity and simplicity]\label{thm:main}
Let $\Gamma$ be a finite ADE Dynkin diagram with at least two vertices, and let $\C$ be any complex fusion category realizing its Fibonacci--Coxeter fusion rules. The following are equivalent:
\begin{enumerate}
\item $\Gamma$ is connected;
\item $\Z(\C)$ is simple;
\item $\Z(\C)$ is prime;
\item every nonunit simple object of $\Z(\C)$ tensor-generates $\Z(\C)$.
\end{enumerate}
In particular, for connected $\Gamma$ one has
\begin{equation}\label{eq:simple}
 \FusSub\bigl(\Z(\C)\bigr)=\{\Vec,\Z(\C)\}.
\end{equation}
\end{theorem}

\begin{corollary}[Morita obstruction]\label{cor:morita}
Under the hypotheses of Theorem~\ref{thm:main}, if $\Gamma$ is connected, no fusion category categorically Morita equivalent to $\C$ admits a braiding.
\end{corollary}

\begin{corollary}[Based-ring formulation]\label{cor:ring}
Under the same connectedness hypothesis, the based fusion ring $K_0(\Z(\C))$ has no nontrivial proper based fusion subrings.
\end{corollary}

For the positive Fibonacci realizations of \cite{HL}, the centers are unitary MTCs. Within each of the $A$, $D$, and $E$ series these centers are pairwise inequivalent, so both $A_n$ ($n\geq 2$) and $D_n$ ($n\geq 4$) give infinite families of simple unitary MTCs (Corollary~\ref{cor:family}). These centers are not weakly integral and hence not weakly group-theoretical. These categories are simultaneously simple and Witt trivial, exhibiting the distinction between irreducibility under fusion and irreducibility under condensation. Together with the Morita obstruction, these properties suggest that the ADE centers may constitute a new infinite family of exotic modular tensor categories beyond the classical constructions from finite groups and quantum groups. Their non-weak-integrality excludes weakly group-theoretical realizations, while determining whether they admit quantum-group realizations remains an important open problem.

The first nontrivial connected case has a subfactor-theoretic antecedent: the positive $A_2$ realization is the dual even part of the $2D2$ subfactor \cite[\S5.1]{IMP}; see also \cite[\S7.2]{HL}. Its center is braided equivalent to the center of the principal even part, whose modular data were computed by Grossman--Izumi \cite{GI}. Those data already imply simplicity in this case (Remark~\ref{rem:2d2}). Our result extends this phenomenon uniformly to all nontrivial connected finite ADE diagrams, without determining the modular data of their centers.

The Drinfeld center is a braided invariant of the categorical Morita class of a fusion category. Liu--Palcoux--Ren \cite[Theorem~5.1]{LPR} show that a nonpointed simple fusion category has a simple center precisely when it admits no braiding. Their proof uses the images of centralizing subcategories under the forgetful functor, a mechanism also used in \cite[proof of Theorem~9.12]{ENO}. The Fibonacci--Coxeter categories considered here, however, have proper rank-two fusion subcategories generated by individual vertices. We show how the Coxeter multiplication rules overcome this obstruction.

More precisely, the forgetful restriction to any nontrivial fusion subcategory of $\Z(\C)$ is dominant when $\Gamma$ is connected. The inclusion $X_s\hookrightarrow X_s^{\otimes2}$ forces half-braidings on sums of tensor units to be trivial. Parabolic classification and a coefficient comparison across a Dynkin edge then exclude all other proper forgetful images. If a nontrivial proper fusion subcategory of the center existed, both it and its M\"uger centralizer would dominate $\C$. The dimension product would force the forgetful restrictions to be equivalences, contradicting noncommutativity of the fusion ring at a Dynkin edge. Thus the proof passes directly from local fusion relations to global categorical simplicity.

Section~\ref{sec:coxeter} records the Coxeter input. Sections~\ref{sec:unit} and \ref{sec:dominance} establish unit support and forgetful dominance. Section~\ref{sec:proof} proves the main result via a general center-simplicity criterion. Consequences and scope are discussed in Section~\ref{sec:consequences}.

\section{Fibonacci--Coxeter fusion rules and parabolic subcategories}\label{sec:coxeter}
Throughout, fusion categories are finite semisimple rigid $\mathbb C$-linear tensor categories with simple tensor unit. Fusion subcategories are full and replete, contain the tensor unit, and are closed under finite direct sums, subobjects, tensor products and duals. We write $X\prec Y$ when $X$ is a direct summand of $Y$.

Let $(W,S)$ be the finite Coxeter system corresponding to $\Gamma$, with length function $\ell:W\to\mathbb Z_{\geq0}$ and Coxeter matrix $(m_{st})$. We label the simple isomorphism classes of $\C$ bijectively by $W$, with representatives
\[
 \Irr(\C)=\{X_w\mid w\in W\},\qquad X_e=\one,
\]
and assume the following rule for $s\in S$ and $w\in W$:
\begin{equation}\label{eq:mult}
 X_s\otimes X_w\cong
 \begin{cases}
 X_{sw},&\ell(sw)=\ell(w)+1,\\
 X_{sw}\oplus X_w,&\ell(sw)=\ell(w)-1.
 \end{cases}
\end{equation}
In particular, $X_s\cong X_s^*$ and
\begin{equation}\label{eq:fib}
 X_s^{\otimes2}\cong\one\oplus X_s.
\end{equation}
Iterating the increasing-length rule along a reduced expression for $w$ expresses $X_w$ as the corresponding tensor product of the $X_s$. In particular, if $\ell(wt)=\ell(w)+1$, appending $t$ to such an expression gives $X_w\otimes X_t\cong X_{wt}$. The quadratic relation makes $\FPdim(X_s)=\varphi=(1+\sqrt5)/2$, so $\FPdim(X_w)=\varphi^{\ell(w)}$. See \cite[equation (1.3) and Theorem~1.3]{HL} for the Coxeter--Hecke rules and their realization.

For $J\subseteq S$, write $W_J=\langle J\rangle$ for the standard parabolic subgroup and $\C_J=\langle X_s:s\in J\rangle$ for the full fusion subcategory it generates. The reduced-word description, the duality of the generators, and \eqref{eq:mult} give $\Irr(\C_J)=\{X_w:w\in W_J\}$. The following proof of exhaustion is the generator extraction argument of \cite[Proposition~7.2]{HL}, which applies directly to the fusion rules.

\begin{lemma}[Parabolic classification]\label{lem:parabolic}
Every fusion subcategory of $\C$ is $\C_J$ for some $J\subseteq S$.
\end{lemma}
\begin{proof}
Let $\E\subseteq\C$ be a fusion subcategory and suppose $X_w\in\E$, with $w\ne e$. Choose a reduced expression $w=sv$, where $s\in S$ and $\ell(v)=\ell(w)-1$. By \eqref{eq:mult}, $X_w\cong X_s\otimes X_v$. Since $\one\prec X_v\otimes X_v^*$, we have
\[
 X_s^{\otimes2}\prec X_w\otimes X_w^*\cong X_s\otimes(X_v\otimes X_v^*)\otimes X_s.
\]
Thus $X_s\in\E$, by the quadratic rule \eqref{eq:fib}. In addition, the decreasing-length case of \eqref{eq:mult} gives
\[
 X_s\otimes X_w\cong X_v\oplus X_w,
\]
so $X_v\in\E$. Repeating the argument extracts every simple generator appearing in a reduced expression for $w$.

Let $J$ be the set of $s\in S$ for which $X_s\in\E$. The preceding argument shows that any simple object of $\E$ lies in $\C_J$. The converse follows because $\E$ contains the generators $X_s$ for $s\in J$. Hence $\E=\C_J$.
\end{proof}

We will use two elementary Coxeter facts. If $t\notin J$ and $w\in W_J$, then
\begin{equation}\label{eq:length}
 \ell(tw)=\ell(wt)=\ell(w)+1,
\end{equation}
because no reduced expression for an element of $W_J$ can have a left or right descent outside $J$. If $s,t$ are adjacent vertices of a simply laced Dynkin diagram, then $m_{st}=3$, the words $st$ and $ts$ represent distinct elements, and $\ell(tst)=3$.

\section{Central objects supported on the tensor unit}\label{sec:unit}
Let
\[
 F:\Z(\C)\longrightarrow\C
\]
denote the forgetful tensor functor. Objects in the Drinfeld center are pairs $(V,c_{V,-})$, with $c_{V,X}:V\otimes X\to X\otimes V$ a natural half-braiding. The next lemma identifies the central objects whose images under $F$ are sums of tensor units.

\begin{lemma}[Unit support]\label{lem:unit}
Suppose $(V,c)\in\Z(\C)$ and $F(V,c)\cong\one^{\oplus m}$ for some $m\geq0$. Then $(V,c)\cong\one_{\Z(\C)}^{\oplus m}$. In particular, a fusion subcategory of $\Z(\C)$ whose underlying objects are direct sums of the tensor unit is $\Vec$.
\end{lemma}
\begin{proof}
Identify the underlying object $V$ with $U\otimes\one$, where $U$ is a complex vector space of dimension $m$. For each $s\in S$, simplicity of $X_s$ identifies the half-braiding $c_{V,X_s}$, using the unit constraints, with an invertible linear map
\[
 M_s\in\operatorname{GL}(U).
\]
The half-braiding hexagon identifies $c_{V,X_s\otimes X_s}$ with the map given by $M_s^2$ on the multiplicity space $U$ tensored with the identity on $X_s\otimes X_s$. Choose a nonzero inclusion $i_s:X_s\to X_s\otimes X_s$, which exists by \eqref{eq:fib}. Naturality in the second variable gives
\[
 (i_s\otimes\id_V)c_{V,X_s}=c_{V,X_s\otimes X_s}(\id_V\otimes i_s).
\]
After the identifications above, this reduces to $M_s=M_s^2$. Since $M_s$ is invertible, $M_s=\id_U$.

The objects $X_s$ tensor-generate $\C$. The half-braiding hexagon, naturality, and closure under direct sums and summands therefore show that $c_{V,X}$ is the canonical trivial half-braiding for every $X\in\C$. Hence $(V,c)$ is a direct sum of $m$ copies of the tensor unit of $\Z(\C)$.
\end{proof}
\begin{remark}
If one used only the unit summand $\one\prec X_s^{\otimes2}$, naturality would yield $M_s^2=\id_U$ and would not rule out nontrivial signs. The summand $X_s\prec X_s^{\otimes2}$ is what forces $M_s=\id_U$.
\end{remark}

\section{Dominance of forgetful restrictions}\label{sec:dominance}
A tensor functor $G:\A\to\B$ between fusion categories is called \emph{dominant} if every simple object of $\B$ occurs as a direct summand of $G(A)$ for some $A\in\A$. This is sometimes called a surjective tensor functor in the fusion-category literature \cite[\S6.3]{EGNO}.

\begin{proposition}[Forgetful dominance]\label{prop:dominance}
Let $\Gamma$ be connected and have at least two vertices. If $\D\subseteq\Z(\C)$ is a nontrivial fusion subcategory, then
\[
 F|_{\D}:\D\longrightarrow\C
\]
is dominant.
\end{proposition}
\begin{proof}
Let $\E$ be the full additive subcategory spanned by the simple summands of all $F(Z)$ with $Z\in\D$. If $X\prec F(Z)$ and $Y\prec F(Z')$, then $X\otimes Y\prec F(Z\otimes Z')$ and $X^*\prec F(Z^*)$. Thus the given simple summands are closed under the constituents of tensor products and under duals. They include the unit, so $\E$ is a fusion subcategory. By Lemma~\ref{lem:parabolic}, $\E=\C_J$ for some $J\subseteq S$. If $J=\varnothing$, every object in $\D$ has underlying object supported on $\one$, so Lemma~\ref{lem:unit} gives $\D=\Vec$. Thus $J\ne\varnothing$.

Suppose for contradiction that $J\ne S$. Connectedness of $\Gamma$ yields adjacent vertices
\[
 s\in J,\qquad t\in S\setminus J,\qquad m_{st}=3.
\]
The simple object $X_s$ occurs in $F(Z)$ for some $Z\in\D$. Write
\begin{equation}\label{eq:support}
 [F(Z)]=\sum_{w\in W_J}m_w[X_w],\qquad m_w\in\mathbb Z_{\geq0},\quad m_s>0.
\end{equation}
The half-braiding of $Z$ with $X_t$ supplies an isomorphism
\[
 X_t\otimes F(Z)\cong F(Z)\otimes X_t.
\]
By \eqref{eq:length}, both multiplications increase length on $W_J$. The left and right increasing-length rules then give
\begin{equation}\label{eq:coeff}
 \sum_{w\in W_J}m_w[X_{tw}]=\sum_{w\in W_J}m_w[X_{wt}].
\end{equation}
Consider the coefficient of $[X_{ts}]$. On the left it equals $m_s>0$, because $tw=ts$ holds precisely when $w=s$. On the right a contribution would require some $w\in W_J$ with $wt=ts$, hence $w=tst$. The braid relation $m_{st}=3$ implies $\ell(tst)=3$, whereas \eqref{eq:length} would give $\ell(wt)=\ell(w)+1=\ell(ts)=2$, so $\ell(w)=1$, a contradiction. Thus the right side of \eqref{eq:coeff} has zero $[X_{ts}]$-coefficient, contradicting $m_s>0$.

We conclude that $J=S$, or $\E=\C$, which is exactly the dominance of $F|_{\D}$.
\end{proof}

\section{M\"uger centralizers and the proof of simplicity}\label{sec:proof}
The center $\Z(\C)$ is nondegenerate and has Frobenius--Perron dimension $\FPdim(\C)^2$ \cite[equation (25) and Corollary~3.9]{DGNO}. For a fusion subcategory $\D$ of a nondegenerate braided fusion category $\B$, the M\"uger centralizer $\D'$ satisfies
\begin{equation}\label{eq:centralizer}
 \FPdim(\D)\FPdim(\D')=\FPdim(\B).
\end{equation}
This is the nondegenerate case of the Frobenius--Perron dimension formula in \cite[Theorem~3.14]{DGNO}.

\begin{lemma}[Dimension comparison for dominant functors]\label{lem:dim}
Let $G:\A\to\B$ be a dominant tensor functor between fusion categories. Then
\[
 \FPdim(\A)\geq\FPdim(\B),
\]
with equality if and only if $G$ is a tensor equivalence.
\end{lemma}
\begin{proof}
The equality criterion is \cite[Proposition~6.3.4]{EGNO}. For the inequality, let $R$ be the right adjoint of $G$. Applied to the tensor unit, \cite[Lemma~6.2.4]{EGNO} gives
\[
 \frac{\FPdim(\A)}{\FPdim(\B)}=\FPdim_{\A}\bigl(R(\one_{\B})\bigr).
\]
Adjunction gives $\dim\operatorname{Hom}_{\A}(\one_{\A},R(\one_{\B}))=1$, so $R(\one_{\B})$ contains the tensor unit and the ratio is at least one.
\end{proof}

Davydov--Nikshych--Ostrik \cite[Theorem~3.12]{DNO} characterize full faithfulness of the forgetful restriction to a center subcategory by dominance of the restriction to its centralizer. The criterion below also follows directly by comparing Frobenius--Perron dimensions.

\begin{proposition}[General center-simplicity criterion]\label{prop:criterion}
Let $\A$ be a fusion category admitting no braiding. Suppose that for every nontrivial fusion subcategory $\D\subseteq\Z(\A)$, the forgetful restriction $\D\to\A$ is dominant. Then $\Z(\A)$ is simple as a fusion category.
\end{proposition}
\begin{proof}
Suppose $\Vec\subsetneq\D\subsetneq\Z(\A)$. Put $d=\FPdim(\A)$, and let $\D'$ be the M\"uger centralizer of $\D$ in $\Z(\A)$. By nondegeneracy,
\[
 \FPdim(\D)\FPdim(\D')=d^2.
\]
Properness gives $\FPdim(\D)<d^2$, so $\FPdim(\D')>1$. Both $\D$ and $\D'$ therefore dominate $\A$ under the forgetful functor. Lemma~\ref{lem:dim} yields
\[
 \FPdim(\D)\geq d,\qquad \FPdim(\D')\geq d.
\]
Their product is $d^2$, hence both dimensions equal $d$. In particular, the restricted forgetful functor $\D\to\A$ is a tensor equivalence, again by Lemma~\ref{lem:dim}. The braiding on $\D$ can then be transported along this equivalence to a braiding on $\A$, a contradiction.
\end{proof}

\begin{proof}[Proof of Theorem~\ref{thm:main}]
Suppose first that $\Gamma$ is connected. Proposition~\ref{prop:dominance} verifies the dominance hypothesis in Proposition~\ref{prop:criterion}. The category $\C$ cannot admit a braiding: since $\Gamma$ has an edge $s-t$, the increasing-length case of \eqref{eq:mult} gives
\[
 X_s\otimes X_t\cong X_{st},\qquad X_t\otimes X_s\cong X_{ts},
\]
and $st\ne ts$ in the Coxeter group. Thus the fusion ring is noncommutative. Proposition~\ref{prop:criterion} now implies \eqref{eq:simple}.

Simplicity implies primeness and is equivalent to tensor-generation by every nonunit simple object. It remains to show that primeness implies connectedness. Suppose $\Gamma=\Gamma_1\sqcup\Gamma_2$, where both parts are nonempty unions of connected components. Let $\C_i$ be the fusion subcategory generated by the vertices of $\Gamma_i$. Products of simples from the two parts give all simple labels uniquely, and the factors commute up to isomorphism by length additivity. Thus $\C$ is a twisted Deligne product of $\C_1$ and $\C_2$. Each factor has trivial universal grading, since the degree $g$ of a generator satisfies $g^2=e=g$ by \eqref{eq:fib}. The tensor splitting theorem \cite[Theorem~3.15]{ENOtwist} gives $\C\simeq\C_1\boxtimes\C_2$, as in the proof of \cite[Corollary~15.3]{HL}. Taking centers gives
\[
 \Z(\C)\simeq\Z(\C_1)\boxtimes\Z(\C_2)
\]
as braided categories. Both factors are nontrivial and nondegenerate, so the center is not prime. This completes the proof.
\end{proof}

\section{Consequences and scope}\label{sec:consequences}
\begin{proof}[Proof of Corollary~\ref{cor:morita}]
Suppose a braided fusion category $\B$ is categorically Morita equivalent to $\C$. By \cite[Theorem~8.12.3]{EGNO}, there is a braided tensor equivalence $\Z(\B)\simeq\Z(\C)$. The braiding on $\B$ defines a fully faithful braided tensor functor
\[
 \B\longrightarrow\Z(\B),\qquad Y\longmapsto(Y,c_{Y,-}).
\]
The center dimension formula gives $\FPdim(\B)=\FPdim(\C)=:d$. Since $1<d<d^2=\FPdim(\Z(\B))$, the essential image is a nontrivial proper fusion subcategory of $\Z(\B)$. The center equivalence carries it to a subcategory of $\Z(\C)$, contrary to Theorem~\ref{thm:main}.
\end{proof}

\begin{proof}[Proof of Corollary~\ref{cor:ring}]
A based fusion subring is a unital subring spanned by a dual-closed subset of the simple-object basis. If $[X]$ and $[Y]$ belong to that subset, every simple summand $U$ of $X\otimes Y$ has positive coefficient in $[X][Y]$. Since the subring is spanned by the selected basis elements, $[U]$ must also belong to that subset. The full additive subcategory on these simples therefore contains the unit and is closed under tensor products, summands and duals. Conversely, the simple basis of a fusion subcategory spans a based fusion subring. Theorem~\ref{thm:main} gives the two possibilities $\mathbb Z[\one]$ and $K_0(\Z(\C))$.
\end{proof}

\begin{corollary}[The positive ADE centers]\label{cor:family}
Let $\Gamma$ be a connected finite ADE diagram with at least two vertices, and let $\C$ be its positive Fibonacci--Coxeter realization. Then $\Z(\C)$ is a simple unitary MTC. As $\Gamma$ varies within each of the $A$, $D$, and $E$ series, these centers are pairwise inequivalent. In particular, both the $A_n$ and $D_n$ series provide infinite families of pairwise inequivalent simple unitary MTCs. All these centers are non-weakly-integral, hence not weakly group-theoretical, and have no nonunit invertible simple objects.
\end{corollary}
\begin{proof}
Theorem~\ref{thm:main} gives simplicity, and the positive realization is unitarizable by \cite[Corollary~1.6]{HL}, so its center is a unitary MTC. Write
\[
 d_\Gamma=\FPdim(\C)=\sum_{w\in W_\Gamma}\varphi^{2\ell(w)}.
\]
Consider the chains of diagrams
\[
 A_2\subset A_3\subset\cdots,\qquad
 D_4\subset D_5\subset\cdots,\qquad
 E_6\subset E_7\subset E_8.
\]
At each inclusion the smaller diagram is obtained by deleting an end vertex from the larger one. Its Coxeter group is therefore a proper standard parabolic subgroup, and its length function is the restriction of the ambient length function. The terms already in $d_\Gamma$ are preserved and the additional terms are positive. Hence the center dimension $\FPdim(\Z(\C))=d_\Gamma^2$ increases strictly along each chain, proving the asserted inequivalences.

Since $\varphi^2=1+\varphi$, we have $d_\Gamma=a+b\varphi$ for positive integers $a,b$. Thus $d_\Gamma^2=(a^2+b^2)+(2ab+b^2)\varphi$ is irrational. Weakly group-theoretical categories are weakly integral \cite{ENO}. Finally, a nonunit invertible simple would generate a nontrivial pointed fusion subcategory. By simplicity this would be the whole center, contradicting its irrational Frobenius--Perron dimension.
\end{proof}

\begin{remark}[Condensation and Witt triviality]\label{rem:witt}
The right adjoint $I$ of the forgetful functor gives a canonical connected \'etale algebra $I(\one)$ in $\Z(\C)$. It is Lagrangian, of Frobenius--Perron dimension $\FPdim(\C)>1$ \cite[Proposition~4.4]{DMNO}. The center is Witt trivial, and the category of local modules over this algebra is $\Vec$. Thus categorical simplicity does not imply complete anisotropy.
\end{remark}

\begin{remark}[The $A_2$ precedent]\label{rem:2d2}
For the positive $A_2$ realization, let $d=\FPdim(\C)=20+8\sqrt5$. The modular data of the $2D2$ center in \cite[Theorem~6.8, Table~6, and Example~6.9]{GI} have $S_{00}=1/d$ and $S_{0X}\geq1/4$ for every nonunit simple $X$. Hence $\FPdim(X)^2\geq d^2/16>d$. A nontrivial proper fusion subcategory and its M\"uger centralizer would each have dimension greater than $d$, contradicting \eqref{eq:centralizer}. This recovers simplicity independently in this case.
\end{remark}

\begin{remark}[The one-vertex exception]
For $\Gamma=A_1$, the two complex tensor realizations of the rank-two fusion rule are the positive Fibonacci and Yang--Lee categories. Each admits a nondegenerate braiding \cite[Section~3]{BD}. For either realization $\A$ with such a braiding, $\Z(\A)\simeq\A\boxtimes\A^{\mathrm{rev}}$ as braided categories \cite[Proposition~3.7]{DGNO}, so the center is neither simple nor prime.
\end{remark}

The theorem describes the structure of the centers without computing their ranks, modular data or associated mapping class group representations. A natural problem is to find uniform formulas for the ranks and modular data of these centers that recover the known results for the positive $A_2$ realization. It would also be interesting to describe the associated mapping class group representations and to determine which of these centers admit quantum-group or conformal-field-theoretic realizations.

\section*{Acknowledgments}
Both authors acknowledge support from the Beijing Natural Science
Foundation Key Program (Grant~Z220002) and the Beijing Natural Science
Foundation (Grant~Z221100002722017).

\par\medskip
\noindent\textbf{AI-use disclosure.}
The AI tool was used as a research assistant.
The authors retain full responsibility for the final
version of the manuscript.

\end{document}